\documentclass{amsart}

\usepackage[margin=1in]{geometry}

\usepackage{graphicx}
\usepackage{amsmath,amssymb,amsfonts,amsthm,amscd}
\usepackage{mathtools,mathrsfs}
\usepackage{bbm,dsfont,centernot,stackrel}
\usepackage{color}
\usepackage{csquotes}

\usepackage[backend=biber,style=numeric,maxbibnames=99]{biblatex}
\usepackage[colorlinks=true,linkcolor=blue,citecolor=red,bookmarks=false]{hyperref}

\numberwithin{equation}{section}
\allowdisplaybreaks

\theoremstyle{plain}
\newtheorem{theorem}{Theorem}[section]
\newtheorem{lemma}[theorem]{Lemma}

\newtheorem{proposition}[theorem]{Proposition}

\theoremstyle{definition}
\newtheorem{definition}[theorem]{Definition}
\newtheorem{example}[theorem]{Example}

\theoremstyle{remark}
\newtheorem{remark}[theorem]{Remark}

\newcommand{\R}{\mathbb{R}}
\newcommand{\Wspdelta}{W^{s,p}_\delta(\R^N)}
\newcommand{\Wsunodelta}{W^{s,1}_\delta(\R^N)}
\newcommand{\Wspqdelta}{W^{s,p,q}_\delta(\R^N)}
\newcommand{\WspduedeltaN}{W^{s,p,2}_\delta(\R^N;\R^N)}

\title{Local versus global integrability in fractional Sobolev spaces with finite horizon}

\author[M.~Caponi]{Maicol Caponi}
\address[M.~Caponi]{
\newline\indent Dipartimento di Ingegneria e Scienze dell'Informazione e Matematica
\newline\indent Università degli Studi dell'Aquila
\newline\indent via Vetoio 1, Coppito, 67100 L'Aquila, Italy}
\email{maicol.caponi@univaq.it}

\author[A.~Carbotti]{Alessandro Carbotti}
\address[A.~Carbotti]{
\newline\indent Dipartimento di Matematica e Fisica \enquote{Ennio De Giorgi}
\newline\indent Università del Salento
\newline\indent via Per Arnesano, 73100 Lecce, Italy}
\email{alessandro.carbotti@unisalento.it}

\author[F.~Solombrino]{Francesco Solombrino}
\address[F.~Solombrino]{
\newline\indent Dipartimento di Scienze e Tecnologie Biologiche ed Ambientali
\newline\indent Università del Salento
\newline\indent via Monteroni 165, 73100 Lecce, Italy}
\email{francesco.solombrino@unisalento.it}

\author[T.~Stanca]{Tommaso Stanca}
\address[T.~Stanca]{
\newline\indent Dipartimento di Matematica e Fisica \enquote{Ennio De Giorgi}
\newline\indent Università del Salento
\newline\indent via Per Arnesano, 73100 Lecce, Italy}
\email{tommaso.stanca@unisalento.it}



\begin{document}

\begin{abstract}
The integrability properties of fractional Sobolev spaces with a finite
interaction horizon are investigated, where the horizon specifies the
maximum distance between interacting points. A sharp classification of Sobolev-type embeddings is established in terms of the classical and fractional critical Sobolev exponents. Different sharp thresholds for global and local integrability are identified.
%and the absence of any general improvement in the intermediate regime is demonstrated by optimal counterexamples.
As an application, the density of smooth compactly supported functions is proved, entailing the equivalence of weak formulations of the peridynamic wave equation. Moreover, a Faber--Krahn inequality and two-sided eigenvalue estimates are derived, revealing the different scaling regimes determined by the interaction horizon.
\end{abstract}

\maketitle

\section{Introduction}

This paper focuses on a lesser-known variant of fractional Sobolev spaces, in the spirit of the theory developed for the \enquote{classical} fractional Sobolev space $W^{s,p}(\R^N)$, which is the space of measurable functions for which the following norm is finite:
$$
\|\cdot\|_{W^{s,p}(\R^N)}=\left(\|\cdot \|^p_{L^p(\R^N)}+[\,\cdot \,]^p_{W^{s,p}(\R^N)}\right)^{1/p},
$$
with
$$
[u]_{W^{s,p}(\R^N)}=\left(\int_{\R^N}\int_{\R^N}\dfrac{|u(x)-u(y)|^p}{|x-y|^{N+sp}}\,\mathrm{d}x\,\mathrm{d}y\right)^{1/p}
$$
called the Gagliardo seminorm of $u$. These spaces have been widely studied, and we recommend~\cite{DinPalVal,LeoFirst} for a gentle introduction to this topic. 

We will instead consider a fractional Sobolev space with finite horizon, in which the Gagliardo seminorm is defined by restricting interactions to pairs of points $x$ and $y$ at distance less than $\delta$, which we call the horizon. The spaces $\Wspdelta$ obtained in this way can be shown to coincide with $W^{s,p}(\R^N)$, with equivalent norms (see Lemma~\ref{WspdeltainWsp}). This is not true in general when we consider spaces with mixed exponents, namely spaces of functions with finite $L^q$-norm and $W^{s,p}_\delta$-seminorm. We will refer to these spaces as $\Wspqdelta$. 

One motivation for the study of $\Wspqdelta$ arises from peridynamics, a relatively recent theory of continuum mechanics introduced in the foundational paper~\cite{Silling}. In this theory, spatial derivatives in classical PDE models are replaced by nonlocal integral operators. More precisely, in~\cite{CocDipMadVal}, fractional Sobolev spaces with finite horizon are introduced in the study of the peridynamic wave equation
\begin{equation}\label{eq:peridynamic}
\begin{cases}
\partial_{tt}u(x,t)+\mathcal{L}^{s,p}_\delta[u(\,\cdot\,,t)](x)=0, &(x,t)\in\R^N\times (0,\infty), \\
u(x,0)=u^0(x),&x\in\R^N, \\
\partial_t u(x,0)=v^0(x),&x\in\R^N.
\end{cases}
\end{equation}
Here $\mathcal{L}^{s,p}_\delta$ is a finite-horizon peridynamic operator modeling the internal interactions in a material. These interactions can be nonlocal but occur only between points within a prescribed distance of each other. Under the assumption of hyperelasticity, the operator $\mathcal{L}^{s,p}_\delta$ is formally defined by
$$
\mathcal{L}^{s,p}_\delta u(x)\coloneqq 2\operatorname{PV}\int_{B_\delta(x)}\frac{|u(x)-u(y)|^{p-2}(u(x)-u(y))}{|x-y|^{N + s p}}\,\mathrm{d}y,
$$
where $0<s<1$ and $1<p<\infty$. 

Following a strategy developed in~\cite{EmmPuh} for the classical fractional Sobolev spaces, the authors of~\cite{CocDipMadVal} require weak solutions of~\eqref{eq:peridynamic} to belong to $L^\infty_{\mathrm{loc}}([0,\infty);W^{s,p,2}_\delta(\R^N;\R^N))$, thus introducing one of the spaces of interest in our analysis.

In this paper, we look for an analogue of the classical Sobolev inequality in these spaces. In the infinite-horizon case, such an inequality has already been proved for measurable functions $u$ with $[u]_{W^{s,p}(\R^N)}<\infty$ that vanish at infinity, i.e., such that for every $\epsilon>0$ the set $\{|u|>\epsilon\}$ has finite measure (see~\cite{DinPalVal,LeoFirst} and~\cite{ArHou} for the anisotropic counterpart). This inequality leads, for example, to the characterization in~\cite{BraCasVaz} of functions for which only the Gagliardo seminorm is assumed to be finite.

In the finite-horizon case, the Sobolev-type inequality we obtain is no longer homogeneous, unlike its classical and infinite-horizon counterparts, where only the $W^{1,p}$ or $W^{s,p}$ seminorm appears on the right-hand side. In our case, the additional $L^q$ term plays a fundamental role, leading us to distinguish between different ranges of $q$. In our main theorem, we restrict ourselves to the case in which the classical and fractional critical Sobolev exponents, denoted by $p^*$ and $p_s^*$, respectively, are defined. Our goal is to show how a bound on the finite-horizon fractional seminorm improves the summability of an $L^q$ function, depending on the value of $q$. 

We can summarize our results in the following theorem.

\begin{theorem}\label{thm:main}
Let $N\ge 2$, $0<s<1$, and $1\le p<N$. Set
$$
p^*\coloneqq\dfrac{Np}{N-p},\qquad p_s^*\coloneqq\dfrac{Np}{N-sp}.
$$
For every $0<\delta<\infty$, $1\le q<\infty$, and $u\in \Wspqdelta$, the following hold:
\begin{enumerate}
\item If $q>p^*$, then $u\in L^{p^*}(\R^N)$, improving global summability;
\item If $1\le q<p_s^*$, then $u\in L^{p_s^*}(\R^N)$, improving local summability;
\item If $p_s^*\le q\le p^*$, there is no general improvement in summability.
More precisely, for every $1\le r<\infty$ with $r\ne q$, there exists
$v\in\Wspqdelta\setminus L^r(\R^N)$.
\end{enumerate}
\end{theorem}

A key difference emerges when comparing the finite-horizon setting with the classical infinite-horizon case. In the latter case, the homogeneous fractional Sobolev inequality yields global integrability in $L^{p_s^*}$ (see~\cite[Theorem~7.6]{LeoFirst}), independently of the additional exponent $q$, and interpolation provides all intermediate integrability exponents. In the finite-horizon setting, however, this global improvement is no longer available when $q>p_s^*$. Instead, the classical critical exponent $p^*$ enters the picture: no general improvement occurs for $p_s^*\le q\le p^*$, whereas a global embedding into $L^{p^*}$ is recovered when $q>p^*$, as in the classical Sobolev inequality (see, e.g.,~\cite[Section~5.6.1]{EvaPDE}). Thus, the loss of long-range interactions produces a genuinely new intermediate regime in which a bound on the finite-horizon seminorm yields no further improvement in summability.

We present two applications. The first is the density of smooth compactly supported functions in $W^{s,p,q}_\delta$ for all finite $p,q\ge 1$. The proof relies on a standard cut-off argument, but for $q>p^*$ the remainder can be controlled by using the improved summability at infinity provided by part~(1) of Theorem~\ref{thm:main}. As a consequence, distributional solutions of~\eqref{eq:peridynamic} in the sense of~\cite{CocDipMadVal} coincide with variational solutions in the sense of~\cite{EmmPuh}. In particular, this equivalence gives a precise meaning to the initial data (Section~\ref{sec:density}).

The second application concerns variational eigenvalue problems in $W^{s,p,q}_\delta$: we prove a Faber--Krahn inequality and two-sided estimates on the first eigenvalue of balls, showing how the ratio $\delta/R$, where $R$ is the radius of the ball, determines whether fractional or classical scaling applies (Section~\ref{sec:faber-krahn}).

The paper is organized as follows. Section~\ref{sec:preliminary} collects preliminary results, including the isoperimetric inequality and the coarea formula for the finite-horizon fractional perimeter. Section~\ref{sec:proofcomplete} contains the proof of Theorem~\ref{thm:main}, together with examples showing its optimality. Sections~\ref{sec:density} and~\ref{sec:faber-krahn} are devoted to the two applications described above.

\section{Fractional Sobolev spaces and fractional perimeter with finite horizon}\label{sec:preliminary}

In what follows, for a measurable subset $E$ of $\R^N$ with $N\ge 1$, we write $|E|$ to denote the Lebesgue measure of $E$. We denote by $\omega_{N-1}$ the surface measure of the unit sphere $\mathbb{S}^{N-1}$ in $\R^N$.

Throughout the remainder of the paper, we fix
$$
0<s<1,\qquad 0<\delta<\infty.
$$
For $1\le p<N$, we define the Sobolev exponent
$$
p^*\coloneqq\frac{Np}{N-p}.
$$
For $1\le p<N/s$, we also introduce the fractional Sobolev exponent
$$
p_s^*\coloneqq\frac{Np}{N-sp}.
$$
We begin by defining the spaces of interest.

\begin{definition}
Let $1\le p<\infty$ and let $u\colon\R^N\to\R$ be a measurable function. We define the finite-horizon fractional Gagliardo seminorm of $u$, with fractional order $s$, exponent $p$, and horizon $\delta$, as
$$
[u]_{W^{s,p}_\delta(\R^N)}\coloneqq \left(\int_{\R^N}{\int_{B_\delta(x)}\dfrac{\left|u(x)-u(y)\right|^p}{|x-y|^{N+sp}}\,\mathrm{d}y}\,\mathrm{d}x\right)^{1/p}.
$$
The space
$$
W^{s,p}_\delta(\R^N)\coloneqq\left\{u\in L^p(\R^N) :[u]_{W^{s,p}_\delta(\R^N)}<\infty \right\},
$$
endowed with the norm
$$
\|\cdot \|_{W^{s,p}_\delta(\R^N)}\coloneqq \left(\|\cdot \|^p_{L^p(\R^N)}+\left[\,\cdot\,\right]^p_{W^{s,p}_\delta(\R^N)}\right)^{1/p},
$$
is called the fractional Sobolev space of order $s$, exponent $p$, and finite horizon $\delta$. We also introduce the space
$$
\mathring{W}^{s,p}_\delta(\R^N)\coloneqq\left\{ u\in L^1_{\mathrm{loc}}(\R^N) : [u]_{W^{s,p}_\delta(\R^N)}<\infty \right\}
$$
and, for fixed $1\le q<\infty$, the space
$$
W^{s,p,q}_\delta(\R^N)\coloneqq\left\{ u\in L^q(\R^N) : [u]_{W^{s,p}_\delta(\R^N)}<\infty \right\}.
$$
We equip this space with the norm
$$
\|\cdot \|_{W^{s,p,q}_\delta(\R^N)}\coloneqq \|\cdot \|_{L^q(\R^N)}+\left[\,\cdot\,\right]_{W^{s,p}_\delta(\R^N)}.
$$
\end{definition}

The next object we define is the finite-horizon counterpart of the fractional perimeter, a functional introduced in~\cite{CafOviSav} that has attracted considerable interest in recent years.

\begin{definition}
Let $E\subset\R^N$ be a measurable set. We define the fractional perimeter of $E$ with order $s$ and finite horizon $\delta$ as
$$
P^s_\delta(E)\coloneqq \left[\chi_E\right]_{\Wsunodelta}=2\int_{E}\int_{\R^N\setminus E}\dfrac{\chi_{\left\{ |x-y|<\delta\right\}}(x,y)}{|x-y|^{N+s}}\,\mathrm{d}y\,\mathrm{d}x.
$$
\end{definition}

We now present some properties of finite-horizon fractional perimeters, adapting the techniques in~\cite{CesNov}. Further properties of a quite general class of nonlocal perimeters, including $P^s_\delta$, can be found, for example, in~\cite{BesBru,BesSte,CarDelIglSch,MazRosTol}. 

We start with the isoperimetric inequality.

\begin{proposition}[Isoperimetric inequality for $P_\delta^s$]
Let $E\subset\R^N$ be a measurable set with $0<|E|<\infty$, and let $B_R$ be the ball of radius $R>0$ centered at the origin such that $|B_R|=|E|$. Then
\begin{equation}\label{eq:iso}
P^s_\delta(E)\ge P^s_\delta(B_R).
\end{equation}
\end{proposition}

\begin{proof}
We set
$$
J(z)\coloneqq\dfrac{\chi_{\{|z|<\delta\}}(z)}{|z|^{N+s}}\quad \text{for }z\in\R^N\setminus\{0\}.
$$
Then
$$
P^s_\delta(E)=2\int_{E}\int_{\R^N\setminus E}J(x-y)\,\mathrm{d}y\,\mathrm{d}x.
$$
For every $\epsilon>0$, we define
$$
J_\epsilon\coloneqq J\wedge\dfrac{1}{\epsilon}\in L^1(\R^N)
$$
and
$$
P_\epsilon(E)\coloneqq 2\int_{E}\int_{\R^N\setminus E}J_\epsilon(x-y)\,\mathrm{d}y\,\mathrm{d}x.
$$
It is straightforward to see that
\begin{equation}\label{eq:P1}
P_\epsilon(E)=2|E|\|J_\epsilon\|_{L^1(\R^N)}-2\int_{E}\int_{E}J_\epsilon(x-y)\,\mathrm{d}y\,\mathrm{d}x.
\end{equation}
For the last integral, we can write
\begin{equation}\label{eq:P2}
\begin{aligned}
\int_{E}{\int_{E}{J_\epsilon(x-y)\,\mathrm{d}y}\,\mathrm{d}x}&=\int_{\R^N}\chi_E(x)(\chi_E*J_\epsilon)(x)\,\mathrm{d}x \\
&\le \int_{\R^N}\chi_{B_R}(x)(\chi_{B_R}*J_\epsilon)(x)\,\mathrm{d}x= \int_{B_R}\int_{B_R}J_\epsilon(x-y)\,\mathrm{d}y\,\mathrm{d}x,
\end{aligned}
\end{equation}
where the inequality follows from the Riesz rearrangement inequality, since $\chi_E^*=\chi_{B_R}$ and $J_\epsilon^*=J_\epsilon$. The latter identity holds because $J_\epsilon$ is radially nonincreasing. From~\eqref{eq:P1} and~\eqref{eq:P2}, it follows that
\begin{equation}\label{eq:Pepsilon}
P_\epsilon(E)\ge 2|B_R|\|J_\epsilon\|_{L^1(\R^N)}-2\int_{B_R}\int_{B_R}J_\epsilon(x-y)\,\mathrm{d}y\,\mathrm{d}x=P_\epsilon(B_R).
\end{equation}
Since $J_\epsilon\uparrow J$ as $\epsilon\to 0$, the monotone convergence theorem gives
$$
P_\epsilon(E)\uparrow P^s_\delta(E),\qquad
P_\epsilon(B_R)\uparrow P^s_\delta(B_R).
$$
Passing to the limit in~\eqref{eq:Pepsilon} yields~\eqref{eq:iso}.
\end{proof}

We next derive the coarea formula in $\mathring{W}^{s,1}_\delta(\R^N)$.

\begin{lemma}[Coarea formula in $\mathring{W}^{s,1}_\delta(\R^N)$]\label{lem:coarea}
For every $u\in\mathring{W}^{s,1}_\delta(\R^N)$, we have
$$
[u]_{\Wsunodelta}=\int_{-\infty}^\infty P^s_\delta(\{u>t\})\,\mathrm{d}t.
$$
\end{lemma}

\begin{proof}
We note that, for every $x,y\in\R^N$,
$$
|u(x)-u(y)|=\int_{-\infty}^\infty \left| \chi_{\{ u>t\}}(x)-\chi_{\{u>t\}}(y)\right|\,\mathrm{d}t,
$$
and so, for $x\neq y$,
$$
\dfrac{|u(x)-u(y)|}{|x-y|^{N+s}}=\int_{-\infty}^\infty \dfrac{\left| \chi_{\{u>t\}}(x)-\chi_{\{u>t\}}(y)\right|}{|x-y|^{N+s}}\,\mathrm{d}t.
$$
Integrating first over $y\in B_\delta(x)$ and then over $x\in\R^N$, and applying Tonelli’s theorem, we obtain the claim.
\end{proof}

The next lemma, which is a P\'olya--Szeg\H{o}-type inequality for the $W^{s,p}_\delta$ seminorm, can be proved by the same argument as for the classical $W^{s,p}$ seminorm in~\cite[Appendix~A]{FraSei} or in~\cite[Section~9]{AlmLie}. For $p=1$, the lemma follows directly from the isoperimetric inequality and the coarea formula.

\begin{lemma}\label{lem:psprinciplefinitehorizon}
Let $1\le p<\infty$ and $1\le q<\infty$. Let $u\in\Wspqdelta$,
and let $u^*$ be its symmetric decreasing rearrangement.
Then $u^*\in\Wspqdelta$ and
\begin{equation}\label{eq:sdrpdelta}
[u^*]_{\Wspdelta}\le [u]_{\Wspdelta}.
\end{equation}
\end{lemma}

\begin{proof}
Since $[|u|]_{\Wspdelta}\le [u]_{\Wspdelta}$, without loss of generality we may assume that $u$ is nonnegative. From the following formula
$$
\int_0^\infty e^{-|x|^2t}t^{(N+sp)/2-1}\,\mathrm{d}t=\Gamma ((N+sp)/2)|x|^{-N-sp},
$$
where $\Gamma$ denotes the Euler gamma function, it follows that
$$
[u]_{\Wspdelta}^p=\dfrac{1}{\Gamma ((N+sp)/2)}\int_0^\infty I_t(u)t^{(N+sp)/2-1}\,\mathrm{d}t,
$$
with
$$
I_t(u)=\int_{\R^N}\int_{\R^N}|u(x)-u(y)|^pe^{-|x-y|^2t}\chi_{B_\delta}(x-y)\,\mathrm{d}y\,\mathrm{d}x\quad\text{for }t\in [0,\infty).
$$
The result then follows from~\cite[Lemma~A.2]{FraSei}, since $u\in L^q(\R^N)$ ensures that $|\{u>\epsilon\}|<\infty$ for every $\epsilon>0$.
\end{proof}

We now prove some useful estimates for the finite-horizon fractional perimeter of balls.

\begin{lemma}\label{stimaper}
There exist two constants $c=c_{N,s}>0$ and $C=C_{N,s}>0$ such that, for every $R>0$,
\begin{equation}\label{eq:stimaper}
c\min\{\delta,R\}^{1-s}R^{N-1}\le P^s_\delta(B_R)\le C\min\{\delta,R\}^{1-s}R^{N-1}.
\end{equation}
In particular,
\begin{equation*}
P_\delta^{s}(B_R)
\asymp
\begin{cases}
R^{N-s}\asymp P^{s}(B_R), & \text{if }R\le\delta,\\
\delta^{1-s}R^{N-1}\asymp\delta^{1-s}P(B_R), & \text{if }R\ge\delta,
\end{cases}
\end{equation*}
where $P^s(B_R)=[\chi_{B_R}]_{W^{s,1}(\R^N)}$ denotes the fractional perimeter of the ball (see~\cite{Garofalo} for an explicit computation), and $P(B_R)$ denotes its classical perimeter.
\end{lemma}

\begin{proof}
Using the change of variables $z=x-y$ in the definition of $P^s_\delta(B_R)$, we obtain
\begin{equation}\label{eq:PsBR}
P^s_\delta(B_R)=2\int_{\{|z|<\delta\}}\int_{B_R\setminus B_R(z)}\dfrac{1}{|z|^{N+s}}\,\mathrm{d}x\,\mathrm{d}z= 2\int_{\{|z|<\delta\}}\dfrac{|B_R\setminus B_R(z)|}{|z|^{N+s}}\,\mathrm{d}z.
\end{equation}
We claim that there exist two constants $c=c_N>0$ and $C=C_N>0$ such that
\begin{equation}\label{geomest}
c R^{N-1}|z|\le\left|B_R\setminus B_R(z)\right|\le C R^{N-1}|z|\quad\text{for every }z\in B_R.
\end{equation}
For $z\in B_R\setminus\{0\}$, let
$$
A_z\coloneqq\left\{x\in B_R \,:\, |x|\ge R-\dfrac{|z|}{2},\,\dfrac{x}{|x|}\cdot\dfrac{z}{|z|}\le -\dfrac{1}{2}\right\},\qquad E_z\coloneqq \left\{x\in B_R \,:\, |x|\ge R-|z|\right\}.
$$
Then 
$$
A_z\subset B_R\setminus B_R(z)\subset E_z\quad\text{for every }z\in B_R\setminus\{0\}.
$$
Indeed, we have
$$
x\in A_z \quad\Longrightarrow \quad|x-z|^2=|x|^2+|z|^2-2x\cdot z\ge  |x|^2+|z|^2+|x||z|\ge R^2\quad\Longrightarrow\quad x\in B_R\setminus B_R(z),
$$
and
$$
x\in B_R\setminus B_R(z)\quad\Longrightarrow\quad |x|\ge|x-z|-|z|\ge R-|z|\quad\Longrightarrow\quad x\in E_z.
$$
Since $A_z$ occupies a fixed fraction of an annulus of thickness $|z|/2$
and $E_z$ is an annulus of thickness $|z|$, the estimates~\eqref{geomest} follow.

We now distinguish between the two cases $R\ge\delta$ and $R<\delta$.
\begin{enumerate}
\item \textbf{Case $R\ge\delta$}. Using~\eqref{eq:PsBR} and~\eqref{geomest}, we obtain
$$
2c R^{N-1}\int_{\{|z|<\delta\}}{\dfrac{1 }{|z|^{N+s-1}}\,\mathrm{d}z} \le P^s_\delta(B_R)\le 2C R^{N-1}\int_{\{|z|<\delta\}}\dfrac{1 }{|z|^{N+s-1}}\,\mathrm{d}z.
$$
Finally, using polar coordinates, we deduce that
$$
\int_{\{|z|<\delta\}}{\dfrac{1 }{|z|^{N+s-1}}\,\mathrm{d}z} 
= \omega_{N-1} \int_0^\delta {\rho ^{-s}\,\mathrm{d}\rho}=\dfrac{\omega_{N-1}}{1-s}\delta^{1-s}.
$$
\item \textbf{Case $R<\delta$}. To obtain a lower bound for $P^s_\delta(B_R)$, we observe that
$$
P^s_\delta(B_R)\ge 2\int_{\{|z|<R\}}\dfrac{\left|B_R\setminus B_R(z)\right|}{|z|^{N+s}}\,\mathrm{d}z.
$$
Hence, using~\eqref{geomest}, we have
$$
P^s_\delta(B_R)\ge 2c R^{N-1}\int_{\{|z|<R\}}\dfrac{1}{|z|^{N+s-1}}\,\mathrm{d}z= 2c\omega_{N-1} R^{N-1}\int_0^R\rho ^{-s}\,\mathrm{d}\rho=\frac{2c\omega_{N-1}}{1-s}R^{N-s}.
$$
To obtain an upper bound, we split the integral as follows:
$$
P^s_\delta(B_R)= 2\int_{\{|z|<R\}}\dfrac{|B_R\setminus B_R(z)|}{|z|^{N+s}}\,\mathrm{d}z+2\int_{\{R\le|z|<\delta\}}\dfrac{|B_R\setminus B_R(z)| }{|z|^{N+s}}\,\mathrm{d}z.
$$
The first term is bounded above by $2C\omega_{N-1}R^{N-s}/(1-s)$
as before, while the second satisfies
$$
2\int_{\{R\le|z|<\delta\}}{\dfrac{\left|B_R\setminus B_R(z)\right| }{|z|^{N+s}}\,\mathrm{d}z}\le 2 C \omega_{N-1}R^N\int_R^\infty \rho ^{-1-s}\,\mathrm{d}\rho = \dfrac{2C \omega_{N-1}}{s}R^{N-s}.
$$
\end{enumerate}
Combining these two cases, we obtain~\eqref{eq:stimaper}.
\end{proof}

\section{Proof of Theorem~\ref{thm:main}}\label{sec:proofcomplete}

In the next three subsections, we prove the three statements of our main theorem. We point out that the argument in the last subsection shows that the improved summability exponents in the first two statements are optimal.

\subsection{Sobolev inequality for $q>p^*$}
\label{subsectreuno}

We start by proving the Sobolev inequality for $p=1$ and then extend it to the full range $1\le p<N$.

\begin{theorem}\label{th:sobinep1}
Let $N\ge 2$ and $1^*=N/(N-1)<q<\infty$. Then there exists a constant $C=C_{N,s,q}>0$ such that
\begin{equation}\label{Sobolevunodelta}
\|u\|_{L^{1^*}(\R^N)}\le C\left(\delta ^{s-1}[u]_{\Wsunodelta}+\delta^{(Nq-N-q)/q}\|u\|_{L^{q}(\R^N)}\right)\quad\text{for every }u\in W^{s,1,q}_\delta (\R^N).
\end{equation}
\end{theorem}

\begin{proof}
We claim that it suffices to prove~\eqref{Sobolevunodelta} for nonnegative, radially nonincreasing functions $u$. Indeed, by~\eqref{eq:sdrpdelta}, the invariance of the $L^{1^*}$ and $L^q$ norms under symmetric decreasing rearrangement, and the fact that $[|u|]_{\Wsunodelta}\le [u]_{\Wsunodelta}$, we obtain
\begin{align*}
\|u\|_{L^{1^*}(\R^N)}&=\||u|^*\|_{L^{1^*}(\R^N)} \\
&\le C\left(\delta ^{s-1}[|u|^*]_{\Wsunodelta}+\delta^{(Nq-N-q)/q}\||u|^*\|_{L^{q}(\R^N)}\right) \\
&\le C\left(\delta ^{s-1} [u]_{\Wsunodelta}+\delta^{(Nq-N-q)/q}\|u\|_{L^{q}(\R^N)}\right).
\end{align*}

Now let $u$ be nonnegative and radially nonincreasing. Since $u\in L^q(\R^N)$, for every $t>0$ we can write $\{u>t\}=B_{r_t}$, where $t\mapsto r_t$ is nonincreasing and $r_t\to 0$ as $t\to\infty$. We set
\begin{equation}\label{eq:bart}
\overline{t}\coloneqq\inf\{t>0:r_t<\delta\}.
\end{equation}
Then $0\le\overline{t}<\infty$, with $r_t\ge\delta$ for $0<t<\overline{t}$ and $r_t<\delta$ for $t>\overline{t}$. We define 
$$
v\coloneqq u\wedge\overline{t},\qquad w\coloneqq u\chi_{B_\delta}.
$$
Then $v$ and $w$ are nonnegative, radially nonincreasing functions. Moreover, since $u\le v+w$, we have
\begin{equation}\label{eq:S1}
\|u\|_{L^{1^*}(\R^N)}\le \|v\|_{L^{1^*}(\R^N)}+\|w\|_{L^{1^*}(\R^N)}.
\end{equation}
Using Hölder's inequality with exponents $q/1^*$ and $(q/1^*)'=q(N-1)/(Nq-N-q)$, we get
\begin{equation}\label{eq:S2}
\|w\|_{L^{1^*}(\R^N)}=\left(\int_{B_\delta}{|u(x)|^{1^*}\,\mathrm{d}x}\right)^{1/1^*}\le \|u\|_{L^q (\R^N)}|B_\delta |^{(Nq-N-q)/(Nq)}=C\delta^{(Nq-N-q)/q}\|u\|_{L^q (\R^N)},
\end{equation}
for some constant $C=C_{N,q}>0$. By the layer-cake formula and Minkowski's integral inequality, we derive
$$
\|v\|_{L^{1^*}(\R^N)}\le\int_0^\infty|\{v>t\}|^{(N-1)/N}\,\mathrm{d}t.
$$
Observe that, for every $t>0$,
$$
\{v>t\} =
\begin{cases}
\emptyset, & \text{if } t\ge \overline{t}, \\
B_{r_t}, & \text{if } t<\overline{t}.
\end{cases}
$$
Then, using the definition of $\overline{t}$, the estimate~\eqref{eq:stimaper} in Lemma~\ref{stimaper}, and the coarea formula in Lemma~\ref{lem:coarea}, we obtain
\begin{equation}\label{eq:S3}
\begin{aligned}
\|v\|_{L^{1^*}(\R^N)}&\le\int_0^{\overline{t}}|B_{r_t}|^{(N-1)/N}\,\mathrm{d}t
\\
&= \left(\frac{\omega_{N-1}}{N}\right)^{(N-1)/N}\int_0^{\overline{t}} r_t^{N-1}\,\mathrm{d}t\\
&\le C\delta^{s-1}\int_0^{\overline{t}}P^s_\delta(B_{r_t})\,\mathrm{d}t\le C\delta ^{s-1}[u]_{\Wsunodelta},
\end{aligned}
\end{equation}
for some constant $C=C_{N,s}>0$. By combining~\eqref{eq:S1}--\eqref{eq:S3}, we finally derive~\eqref{Sobolevunodelta}.
\end{proof}

\begin{remark}
Let $K$ be a nonnegative, radially nonincreasing kernel that is bounded below by a positive constant near the origin. If the associated nonlocal perimeter satisfies
\begin{equation}\label{eq:homperbound}
P_K(B_R)\ge c|B_R|^{1/r}
\end{equation}
for some $c>0$ and $r\ge 1$ and every $R>0$, then, for functions
$u\in L^q(\R^N)$ with $1\le q<\infty$ and finite $K$-seminorm,
denoted by $[u]_{W^{s,1}_K(\R^N)}$, by~\cite[Proposition~4.1]{CesNov} one obtains the homogeneous Sobolev inequality
$$
\|u\|_{L^r(\R^N)}\le C[u]_{W^{s,1}_K(\R^N)}.
$$

For $K(z)=\chi_{B_\delta}(z)/|z|^{N+s}$, however, Lemma~\ref{stimaper} shows that~\eqref{eq:homperbound} cannot hold. In particular, testing the estimate without the $L^q$ term on $u=\chi_{B_R}$ and letting $R\to0$ shows that this term cannot be omitted from~\eqref{Sobolevunodelta}.
\end{remark}

To extend Theorem~\ref{th:sobinep1} to the case $1<p<N$, we need the following lemma.

\begin{lemma}\label{lem:ell}
Let $N\ge 2$ and $1<p<N$. Let $0<\epsilon<s$ and define
$$
\ell\coloneqq\dfrac{p^*}{1^*}=\dfrac{(N-1)p}{N-p}>1.
$$
Then there exists a constant $C=C_{N,p,\epsilon}>0$ such that
$$
[u^\ell]_{W^{s-\epsilon ,1}_\delta (\R^N)}\le C\delta^\epsilon\|u\|_{L^{p^*}(\R^N)}^{\ell-1}[u]_{\Wspdelta}\quad\text{for every }u\in W^{s,p,p^*}_\delta (\R^N) \text{ with }u\ge 0.
$$
\end{lemma}

\begin{proof}
We first observe that 
$$
|u^\ell(x)-u^\ell(y)|\le C_\ell(u^{\ell-1}(x)+u^{\ell-1}(y))|u(x)-u(y)|\quad\text{for a.e.\ }x,y\in\R^N,
$$
and that 
$$
\ell-1=\dfrac{N(p-1)}{N-p}=\dfrac{p^*}{p'}.
$$
Then, using symmetry and Hölder’s inequality with exponents $p'$ and $p$, we get
\begin{align*}
[u^\ell]_{W^{s-\epsilon ,1}_\delta (\R^N)}&=\int_{\R^N}{\int_{B_\delta(x)}{\dfrac{| u^\ell(x)-u^\ell(y)|}{|x-y|^{N+s-\epsilon}}\,\mathrm{d}y}\,\mathrm{d}x} \\
&\le C_\ell\int_{\R^N}{\int_{B_\delta(x)}{(u^{\ell-1}(x)+u^{\ell-1}(y))\dfrac{\left| u(x)-u(y)\right|}{|x-y|^{N+s-\epsilon}}\,\mathrm{d}y}\,\mathrm{d}x} \\
&=2C_\ell \int_{\R^N}{\int_{B_\delta(x)}{\dfrac{u^{\ell-1}(x)}{|x-y|^{(N/p')-\epsilon}}\dfrac{\left| u(x)-u(y)\right|}{|x-y|^{(N/p)+s}}\,\mathrm{d}y}\,\mathrm{d}x} \\
&\le 2C_\ell  \left(\int_{\R^N}{\int_{B_\delta(x)}{\dfrac{u^{p^*}(x)}{|x-y|^{N-\epsilon p'}}\,\mathrm{d}y}\,\mathrm{d}x}\right) ^{1/p'}\left( \int_{\R^N}{\int_{B_\delta(x)}{\dfrac{\left| u(x)-u(y)\right|^p}{|x-y|^{N+sp}}\,\mathrm{d}y}\,\mathrm{d}x}\right)^{1/p} \\
&=C\delta^\epsilon \|u\|_{L^{p^*}(\R^N)}^{\ell-1}[u]_{\Wspdelta},
\end{align*}
for some constant $C=C_{N,p,\epsilon}>0$.
\end{proof}

Lemma~\ref{lem:ell} allows us to extend inequality~\eqref{Sobolevunodelta} to the case $1<p<N$, yielding the following result.

\begin{theorem}\label{thm:q>p^*}
Let $N\ge 2$, $1\le p<N$, and $q>p^*$. Then there exists a constant $C=C_{N,s,p,q}>0$ such that
\begin{equation}\label{Sobolevpdelta}
\|u\|_{L^{p^*}(\R^N)}\le C\left(\delta ^{s-1}[u]_{\Wspdelta}+\delta^{(Nq-Np-pq)/(pq)}\|u\|_{L^{q}(\R^N)}\right)\quad\text{for every }u\in W^{s,p,q}_\delta (\R^N).
\end{equation}
\end{theorem}

\begin{proof}
In what follows, $C$ denotes a constant depending only on $N,s,p,q$. The case $p=1$ follows from Theorem~\ref{th:sobinep1}, so we assume that $1<p<N$. Without loss of generality, we may also assume that $u\ge 0$. 

We first prove that~\eqref{Sobolevpdelta} holds for $u\in W^{s,p,q}_\delta (\R^N)\cap L^{p^*}(\R^N)$. We observe that
$$
\|u\|_{L^{p^*}(\R^N)}=\|u^\ell\|_{L^{1^*}(\R^N)}^{1/\ell},
$$
and $u^\ell\in L^{q/\ell}(\R^N)$, with $q>p^*$ equivalent to $q/\ell>1^*$. By Lemma~\ref{lem:ell} with $\epsilon=s/2$, we have
$u^\ell\in W^{s/2,1,q/\ell}_\delta(\R^N)$. Applying~\eqref{Sobolevunodelta} with $s/2$ and $q/\ell$ in place of $s$ and $q$, respectively, we obtain
\begin{align*}
\|u\|_{L^{p^*}(\R^N)}&=\|u^\ell\|_{L^{1^*}(\R^N)}^{1/\ell} \\
&\le C \left( \delta^{s/2-1}[u^\ell]_{W^{s/2,1}_\delta (\R^N)}+\delta^{(Nq-q-N\ell)/q}\|u^\ell\|_{L^{q/\ell}(\R^N)}\right) ^{1/\ell} \\
&\le C \left( \delta^{s-1}\|u\|_{L^{p^*}(\R^N)}^{\ell-1}[u]_{\Wspdelta}+\delta^{(Nq-q-N\ell)/q}\|u\|_{L^{q}(\R^N)}^\ell\right) ^{1/\ell} \\
&\le C \left( \delta^{(s-1)/\ell}\|u\|_{L^{p^*}(\R^N)}^{1-1/\ell}[u]_{\Wspdelta}^{1/\ell}+\delta^{(Nq-q-N\ell)/(q\ell)}\|u\|_{L^{q}(\R^N)}\right).
\end{align*}
If $\|u\|_{L^{p^*}(\R^N)}=0$, there is nothing to prove. Otherwise, it follows that
\begin{equation}\label{eq:bb}
\|u\|_{L^{p^*}(\R^N)}\left( 1-C\delta^{(s-1)/\ell}\left(\dfrac{[u]_{\Wspdelta}}{\|u\|_{L^{p^*}(\R^N)}}\right)^{1/\ell}\right)\le C\delta^{(Nq-q-N\ell)/(q\ell)}\|u\|_{L^q(\R^N)}.
\end{equation}
We distinguish two cases.
\begin{enumerate}
\item \textbf{Case}
$$
1-C\delta^{(s-1)/\ell}\left(\dfrac{[u]_{\Wspdelta}}{\|u\|_{L^{p^*}(\R^N)}}\right)^{1/\ell}\le 1/2.
$$
It follows that
$$
\|u\|_{L^{p^*}(\R^N)}\le 2^\ell C^\ell\delta^{s-1}[u]_{\Wspdelta}.
$$
\item \textbf{Case}
$$
1-C\delta^{(s-1)/\ell}\left(\dfrac{[u]_{\Wspdelta}}{\|u\|_{L^{p^*}(\R^N)}}\right)^{1/\ell}> 1/2.
$$
From~\eqref{eq:bb}, we conclude that
$$
\|u\|_{L^{p^*}(\R^N)}\le 2C\delta^{(Nq-q-N\ell)/(q\ell)}\|u\|_{L^{q}(\R^N)}=2C\delta^{(Nq-Np-pq)/(pq)}\|u\|_{L^{q}(\R^N)}.
$$
\end{enumerate}
Combining the two cases, we obtain~\eqref{Sobolevpdelta}.

Now let $u\in W^{s,p,q}_\delta (\R^N)$. For $n\in\mathbb{N}$, we define
$$
f_n(t)\coloneqq
\begin{cases}
0, &\text{if }0\le t<1/n, \\
t-1/n, &\text{if }1/n\le t\le n, \\
n-1/n, &\text{if }t> n,
\end{cases}
$$
and $u_n\coloneqq f_n \circ u$. Then $\|u_n\|_{L^q(\R^N)}\le \|u\|_{L^q(\R^N)}$ and
$$
\int_{\R^N}|u_n|^{p^*}\mathrm{d}x=\int_{\{u>1/n\}}|u_n|^{p^*}\mathrm{d}x\le \left(n-\frac{1}{n}\right)^{p^*}|\{u>1/n\}|<\infty,
$$
since $u\in L^q(\R^N)$. Moreover, since $f_n$ is $1$-Lipschitz, for every $x,y\in\R^N$ we have
$$
|u_n(x)-u_n(y)|\le |u(x)-u(y)|,
$$
which yields $[u_n]_{\Wspdelta}\le [u]_{\Wspdelta}$. Hence, $u_n\in W^{s,p,q}_\delta (\R^N)\cap L^{p^*}(\R^N)$ and we can apply the previous step to write
\begin{align*}
\|u_n\|_{L^{p^*}(\R^N)}&\le C\left(\delta^{s-1}[u_n]_{\Wspdelta}+\delta^{(Nq-Np-pq)/(pq)}\|u_n\|_{L^{q}(\R^N)}\right) \\ 
&\le C\left(\delta^{s-1} [u]_{\Wspdelta}+\delta^{(Nq-Np-pq)/(pq)}\|u\|_{L^{q}(\R^N)}\right).
\end{align*}
Since $u_n\to u$ a.e.\ as $n\to\infty$, Fatou's lemma applied to the
left-hand side yields~\eqref{Sobolevpdelta}.
\end{proof}

\subsection{Sobolev inequality for $1\le q<p_s^*$}

In this subsection, we fix $1\le q<p_s^*$ and show that a bound on the $W^{s,p}_\delta$ seminorm is sufficient to improve local integrability. We start by showing that every function in $\mathring{W}^{s,p}_\delta(\R^N)$ belongs to $L^p_{\mathrm{loc}}(\R^N)$.

\begin{lemma}\label{lem:local-lp}
Let $1\le p<\infty$ and $1\le q<\infty$. Then
$\mathring{W}^{s,p}_\delta(\R^N)\subset L^p_{\mathrm{loc}}(\R^N)$.
Moreover, there exists a constant $C=C_{N,s,p,q}>0$ such that
\begin{equation}\label{LpBdelta}
\|u\|_{L^p(B_\delta)}\le C\left(\delta^s[u]_{\Wspdelta}+\delta^{N/p-N/q}\|u\|_{L^q(\R^N)}\right)\quad\text{for every }u\in W^{s,p,q}_\delta(\R^N).
\end{equation}
\end{lemma}

\begin{proof}
Let $u\in \mathring{W}^{s,p}_\delta (\R^N)$. For a.e.\ $x \in \R^N$, we have
$$
|u(x)|\le\frac{1}{|B_\delta|}\int_{B_\delta(x)} |u(x)-u(y)|\,\mathrm{d}y+\frac{1}{|B_\delta|}\int_{B_\delta(x)} |u(y)|\,\mathrm{d}y.
$$
Hence, by Jensen's inequality,
$$
|u(x)|^p\le\frac{2^{p-1}}{|B_\delta|}\int_{B_\delta(x)} |u(x)-u(y)|^p\,\mathrm{d}y+\frac{2^{p-1}}{|B_\delta|^p}\left(\int_{B_\delta(x)} |u(y)|\,\mathrm{d}y\right)^p,
$$
and so, for every $R>0$,
\begin{align*}
\int_{B_R}|u(x)|^p\,\mathrm{d}x&\le\frac{2^{p-1}\delta^{N+sp}}{|B_\delta|}\int_{B_R}\int_{B_\delta(x)}\frac{|u(x)-u(y)|^p}{|x-y|^{N+s p}}\,\mathrm{d}y\,\mathrm{d}x+\frac{2^{p-1}}{|B_\delta|^p}\int_{B_R}\left(\int_{B_\delta(x)}|u(y)|\,\mathrm{d}y\right)^p\mathrm{d}x\\
&\le\frac{2^{p-1}\delta^{N+s p}}{|B_\delta|}\int_{\R^N}\int_{B_\delta}\frac{|u(x)-u(x-y)|^p}{|y|^{N+s p}}\,\mathrm{d}y\,\mathrm{d}x+\frac{2^{p-1}|B_R|}{|B_\delta|^p}\left(\int_{B_{R+\delta}}|u(y)|\,\mathrm{d}y\right)^p,
\end{align*}
which gives $\mathring{W}^{s,p}_\delta(\R^N)\subset L^p_{\mathrm{loc}}(\R^N)$.

If we further assume that $u\in\Wspqdelta$ and take $R=\delta$, then applying Hölder’s inequality with exponents $q$ and $q'$ to the last term gives
$$
\|u\|_{L^p(B_\delta)}^p\le C\left(\delta^{sp}[u]^p_{\Wspdelta}+\delta^{N-Np+Np/q'}\|u\|^p_{L^q(\R^N)}\right),
$$
for some constant $C=C_{N,s,p,q}>0$, which yields~\eqref{LpBdelta}.
\end{proof}

In the next lemma, we show that $\Wspdelta$ and $W^{s,p}(\R^N)$ coincide with equivalent norms. For $p=2$, the corresponding norm equivalence was established in~\cite[Proposition~3.18]{CocDipMadOrlVal} for the energy space of the linear peridynamics model.

\begin{lemma}\label{WspdeltainWsp}
Let $1\le p<\infty$. Then there exists a constant
$C=C_{N,s,p}>0$ such that
$$
[u]_{W^{s,p}(\R^N)} \le C\left([u]_{\Wspdelta}+\delta^{-s}\|u\|_{L^p(\R^N)}\right) \quad\text{for every }u\in\Wspdelta.
$$
In particular, the spaces $\Wspdelta$ and $W^{s,p}(\R^N)$ coincide with equivalent norms.
\end{lemma}

\begin{proof}
Splitting the integral, we obtain
\begin{align*}
[u]_{W^{s,p}(\R^N)}&=  \left(\int_{\R^N}{\int_{\R^N}\dfrac{\left|u(x)-u(y)\right|^p}{|x-y|^{N+sp}}\,\mathrm{d}y}\,\mathrm{d}x\right)^{1/p} \\
&=  \left(\int_{\R^N}{\int_{B_\delta(x)}\dfrac{\left|u(x)-u(y)\right|^p}{|x-y|^{N+sp}}\,\mathrm{d}y}\,\mathrm{d}x + \int_{\R^N}{\int_{\R^N\setminus B_\delta(x)}\dfrac{\left|u(x)-u(y)\right|^p}{|x-y|^{N+sp}}\,\mathrm{d}y}\,\mathrm{d}x\right)^{1/p} \\
&\le  \left([u]_{\Wspdelta}^p+2^p\int_{\R^N}|u(x)|^p{\int_{\R^N\setminus B_\delta(x)}\dfrac{1}{|x-y|^{N+sp}}\,\mathrm{d}y}\,\mathrm{d}x\right)^{1/p} \\
&\le C\left( [u]_{\Wspdelta}+\delta^{-s}\|u\|_{L^p(\R^N)}\right),
\end{align*}
for some constant $C=C_{N,s,p}>0$. Conversely, $[u]_{\Wspdelta}\le [u]_{W^{s,p}(\R^N)}$ follows directly from the definition. Since the two norms $\|\,\cdot\,\|_{\Wspdelta}$ and $\|\,\cdot\,\|_{W^{s,p}(\R^N)}$ have the same $L^p$ term, the claimed equivalence follows.
\end{proof}

We are now ready to prove the Sobolev-type inequality that improves local integrability. The idea of the proof is to use the Lemmas~\ref{lem:local-lp} and~\ref{WspdeltainWsp} to control the $W^{s,p}(\R^N)$ seminorm of a truncation of $u$. The improvement in local summability then follows from the well-known fractional Sobolev inequality for $W^{s,p}(\R^N)$, whose proof can be found in~\cite{DinPalVal,LeoFirst}. We point out that another proof of the classical inequality, valid only for \(p=1\), is given in~\cite{PonSpe}. It uses the fractional perimeter and the coarea formula, as we did in the Subsection~\ref{subsectreuno}.

\begin{theorem}
Let $1\le p<N/s$ and $1\le q<p_s^*$. Then there exists a constant
$C=C_{N,s,p,q}>0$ such that
\begin{equation}\label{Sobolevpsstar}
\|u\|_{L^{p_s^*}(\R^N)}\le C\left([u]_{\Wspdelta}
+\delta^{(Nq-Np-spq)/(pq)}\|u\|_{L^q(\R^N)}\right)
\quad\text{for every }u\in W^{s,p,q}_\delta(\R^N).
\end{equation}
\end{theorem}

\begin{proof} 
In what follows, $C$ denotes a constant depending only on $N,s,p,q$.

As in the proof of Theorem~\ref{th:sobinep1}, we may assume that $u$
is nonnegative and radially nonincreasing. With $\overline{t}$ defined
as in~\eqref{eq:bart}, we set
$$
v\coloneqq u\wedge \overline{t},\qquad w\coloneqq(u-\overline{t})\chi_{B_\delta}.
$$
Then $u=v+w$, and hence
$$
\|u\|_{L^{p_s^*}(\R^N)}\le \|v\|_{L^{p_s^*}(\R^N)}+\|w\|_{L^{p_s^*}(\R^N)}.
$$
Since $v\le \overline{t}$ and $v\le u$, we have
$$
\|v\|_{L^{p_s^*}(\R^N)}\le \overline{t}^{1-q/p_s^*}\|u\|_{L^q(\R^N)}^{q/p_s^*}.
$$
Using $\overline{t}|B_\delta|^{1/q}\le\|u\|_{L^q(\R^N)}$, we obtain
$$
\|v\|_{L^{p_s^*}(\R^N)}\le C\delta^{(Nq-Np-spq)/(pq)}\|u\|_{L^q(\R^N)}.
$$
Furthermore, $w=(u-\overline{t})\vee 0$ almost everywhere, so
$$
[w]_{\Wspdelta}\le [u]_{\Wspdelta}.
$$
Estimate~\eqref{LpBdelta} gives
$$
\|w\|_{L^p(\R^N)}\le \|u\|_{L^p(B_\delta)}\le C\left(\delta^s[u]_{\Wspdelta}+\delta^{(Nq-Np)/(pq)}\|u\|_{L^q(\R^N)}\right).
$$
By Lemma~\ref{WspdeltainWsp} and the fractional Sobolev inequality (see~\cite[Theorem~7.6]{LeoFirst}), it follows that
\begin{align*}
\|w\|_{L^{p_s^*}(\R^N)} &\le C[w]_{W^{s,p}(\R^N)}\\
&\le C\left([w]_{\Wspdelta}+\delta^{-s}\|w\|_{L^p(\R^N)}\right)\\
&\le C\left([u]_{\Wspdelta}+\delta^{(Nq-Np-spq)/(pq)}\|u\|_{L^q(\R^N)}\right).
\end{align*}
Combining the estimates for $v$ and $w$ yields~\eqref{Sobolevpsstar}.
\end{proof}

\begin{remark}
It is straightforward to verify that the embedding inequalities~\eqref{Sobolevpdelta} and~\eqref{Sobolevpsstar} remain valid at the respective endpoint values $q=p^*$ and $q=p_s^*$. We omitted these cases from the statements because they yield no improvement in the summability of $u$.
\end{remark}

\subsection{Optimality}
The results proved so far yield the following conclusions for $1\le p<N$:
\begin{enumerate}
\item If $q>p^*$, we obtain improved summability at infinity.
\item If $1\le q<p_s^*$, we obtain improved local summability.
\end{enumerate}
It remains to determine whether a bound on the $W^{s,p}_\delta$ seminorm improves summability when $p_s^*\le q\le p^*$.

The following counterexamples settle this question and show that the summability exponents obtained above are optimal.

\begin{example}\label{ex1}
Let $N\ge 2$, $1\le p<N$, and $1<q<\infty$. Then, for every $1\le r<p^*\wedge q$, there exists $u\in W^{s,p,q}_\delta(\R^N)\setminus L^r(\R^N)$.

We set $\gamma\coloneqq N/r$ and define
$$
u(x)\coloneqq
\begin{cases}
\delta ^{-\gamma}, &\text{if }|x|\le \delta, \\
|x|^{-\gamma }, &\text{if }|x|>\delta.
\end{cases}
$$
Then $u\in L^q(\R^N)$ and $u\notin L^r(\R^N)$. It remains to prove that $[u]_{\Wspdelta}<\infty$. In the following estimate, $C$ denotes a positive constant depending only on $N,s,p,r,\delta$. Splitting the outer integral into two parts, we obtain
\begin{align*}
[u]_{W^{s,p}_\delta (\R^N)}^p&= \int_{B_{2\delta}}{\int_{B_\delta}{\dfrac{|u(x)-u(x+h)|^p}{|h|^{N+sp}}\,\mathrm{d}h}\,\mathrm{d}x}+\int_{\R^N\setminus B_{2\delta}}{\int_{B_\delta}{\dfrac{\left| |x|^{-\gamma}-|x+h|^{-\gamma}\right|^p}{|h|^{N+sp}}\,\mathrm{d}h}\,\mathrm{d}x} \\
&\le C\int_{B_{2\delta}}{\int_{B_\delta}{\dfrac{1}{|h|^{N+sp-p}}\,\mathrm{d}h}\,\mathrm{d}x}+ C\int_{\R^N\setminus B_{2\delta}}{|x|^{-(\gamma +1)p}\int_{B_\delta}{\dfrac{1}{|h|^{N+sp-p}}\,\mathrm{d}h}\,\mathrm{d}x} \\
&\le C \left( \int_{B_\delta}{\dfrac{1}{|h|^{N+sp-p}}\,\mathrm{d}h}\right)\left( |B_{2\delta}|+\int_{\R^N\setminus B_{2\delta}}{\dfrac{1}{|x|^{(1+N/r )p}}\,\mathrm{d}x}\right)<\infty.
\end{align*}
In the first inequality, we use the Lipschitz continuity of $u$ for the first integral and the mean value theorem for the second.
The last two integrals are finite because $N+sp-p<N$ and $(1+N/r)p>(1+N/p^*)p=N$.
\end{example}

With slight modifications, the next counterexample also shows that local summability cannot be improved beyond the exponent $p_s^*$ for functions with finite $W^{s,p}$ seminorm on a bounded set. Our argument is inspired by~\cite[Section~6]{DinPalVal}.

\begin{example}\label{ex2}
Let $1\le p<N/s$ and $1\le q<\infty$. Then, for every $p_s^*\vee q<r<\infty$, there exists $u\in W^{s,p,q}_\delta(\R^N)\setminus L^r(\R^N)$. 

We set $\gamma\coloneqq N/r$ and define
$$
u(x)\coloneqq\begin{cases}
|x|^{-\gamma }-\delta ^{-\gamma}, &\text{if }0<|x|\le \delta, \\
0, &\text{if }|x|>\delta.
\end{cases}
$$
Then $u\in L^q(\R^N)$ and $u\notin L^r(\R^N)$. It remains to prove that $[u]_{\Wspdelta}<\infty$. In the following estimates, $C$ denotes a positive constant depending only on $N,s,p,r,\delta$. Since $u$ vanishes outside $B_\delta$, we obtain
\begin{align*}
[u]_{W^{s,p}_\delta(\R^N)}^p = \int_{B_{2\delta}}\int_{B_\delta(x)}\dfrac{|u(x)-u(y)|^p}{|x-y|^{N+sp}}\,\mathrm{d}y\,\mathrm{d}x \le \int_{B_{2\delta}}\int_{B_{2\delta}}\dfrac{\left||x|^{-\gamma}-|y|^{-\gamma}\right|^p}{|x-y|^{N+sp}}\,\mathrm{d}y\,\mathrm{d}x.
\end{align*}
By a scaling argument, it suffices to consider $\delta=1$.

We now write $B_2$ as 
$$
B_2=\{ 0\}\cup\left( \bigcup_{k\in\mathbb{N}_0}{A_k}\right),
$$
with
$$
A_k\coloneqq\left\{x\in\R^N \,:\, \ 2^{-k}\le |x|<2^{-k+1}\right\}.
$$
Then
$$
\int_{B_2}\int_{B_2}\dfrac{\left||x|^{-\gamma}-|y|^{-\gamma}\right|^p}{|x-y|^{N+sp}}\,\mathrm{d}y\,\mathrm{d}x=\sum_{k,j\in\mathbb{N}_0}\int_{A_k}\int_{A_j}{\dfrac{\left||x|^{-\gamma}-|y|^{-\gamma}\right|^p}{|x-y|^{N+sp}}\,\mathrm{d}y\,\mathrm{d}x}\eqqcolon\sum_{k,j\in\mathbb{N}_0}{I_{k,j}}.
$$
To estimate $I_{k,j}$, we distinguish two cases.
\begin{enumerate}
\item \textbf{Case $|k-j|\le 1$}. If $k=j$, we use the change of variables $z=2^k x$, $w=2^ky$ and obtain
$$
I_{k,k}= 2^{k((\gamma +s)p-N)}\int_{B_2\setminus B_1}\int_{B_2\setminus B_1}\dfrac{\left ||z|^{-\gamma}-|w|^{-\gamma}\right|^p}{|z-w|^{N+sp}}\,\mathrm{d}w\,\mathrm{d}z\le C2^{k((\gamma +s)p-N)},
$$
where the double integral is finite because $x\mapsto |x|^{-\gamma}$ is Lipschitz continuous on $B_2\setminus B_1$ and $s<1$.
Since $\gamma<N/p_s^*$, we have $(\gamma+s)p-N<0$, and hence
$$
\sum_{k\in\mathbb{N}_0}{I_{k,k}}<\infty.
$$
The same argument leads to an analogous estimate for $|k-j|=1$.

\item \textbf{Case $|k-j|\ge 2$}. Without loss of generality, suppose that $k\ge j+2$. Then $2|x|\le |y|$ for $x\in A_k$ and $y\in A_j$, and hence
$$
|x-y|\ge |y|-|x|\ge \frac{|y|}{2},\qquad  \left||x|^{-\gamma}-|y|^{-\gamma}\right|^p\le |x|^{-\gamma p}.
$$
Therefore, we may write
\begin{align*}
I_{k,j}&\le C\left( \int_{A_k}{|x|^{-\gamma p}\,\mathrm{d}x} \right) \left( \int_{A_j}{|y|^{-N-sp}\,\mathrm{d}y} \right) \\
&=C\left(\int_{2^{-k}}^{2^{-k+1}}{\rho^{N-\gamma p-1}\,\mathrm{d}\rho}\right)\left(\int_{2^{-j}}^{2^{-j+1}}{\rho^{-sp-1}\,\mathrm{d}\rho}\right)= C 2^{-k(N-\gamma p)}2^{jsp}.
\end{align*}
Since $\gamma<N/p_s^*<N/p$, summing over $k$ gives
$$
\sum_{k\ge j+2}I_{k,j} \le C2^{jsp}\sum_{k\ge j+2}2^{-k(N-\gamma p)} \le C2^{-j(N-sp-\gamma p)}.
$$
Since $N-sp-\gamma p>0$, summing over $j$ gives
$$
\sum_{j\in\mathbb{N}_0}\sum_{k\ge j+2}I_{k,j}<\infty.
$$
\end{enumerate}
Combining the two cases, we obtain $[u]_{\Wspdelta}<\infty$.
\end{example}

\section{Density of $C^\infty_c(\R^N)$
in $W^{s,p,q}_\delta(\R^N)$
and an application to peridynamics}\label{sec:density}

In this section, we show that the inequality~\eqref{Sobolevpdelta} can be used to prove the density of $C^\infty_c(\R^N)$ in $W^{s,p,q}_\delta (\R^N)$.

\begin{theorem}\label{thm:density}
Let $1\le p<\infty$ and $1\le q<\infty$. Then $C^\infty_c(\R^N)$
is dense in $W^{s,p,q}_\delta(\R^N)$.
\end{theorem}

\begin{proof}
We first consider the case $q\le p$. Let $u\in\Wspqdelta$. For $M>0$,
we define the truncated function $u_M\coloneqq(u\wedge M)\vee(-M)$ and obtain
$$
u_M\in L^q(\R^N)\cap L^\infty (\R^N)\subset L^p(\R^N)
$$
and
$$
\dfrac{|u_M(x)-u_M(x-h)|^p}{|h|^{N+sp}}\le \dfrac{|u(x)-u(x-h)|^p}{|h|^{N+sp}}\quad\text{for a.e.\ }(x,h)\in \R^N\times B_\delta. 
$$
Therefore, by dominated convergence, $L^q(\R^N)\cap\Wspdelta$ is dense
in $W^{s,p,q}_\delta(\R^N)$. The claim then follows from the density of
$C^\infty_c(\R^N)$ in $L^q(\R^N)\cap W^{s,p}(\R^N)$ with respect
to both norms simultaneously.

Now suppose that $q>p$. A standard convolution argument, as in the proof of~\cite[Proposition~3.1]{BesBru}, shows that $C^\infty(\R^N)\cap\Wspqdelta$ is dense in $\Wspqdelta$. It therefore suffices to approximate smooth functions in $\Wspqdelta$ by smooth compactly supported functions. Let $u\in C^\infty(\R^N)\cap\Wspqdelta$, and let $\eta\in C^\infty_c(\R^N)$ be a cut-off function satisfying
$$
\operatorname{supp}\eta\subset B_2,\qquad 0\le\eta\le 1,\qquad \eta=1\text{ in }B_1, \qquad |\nabla\eta |\le 2\text{ on }B_2.
$$
For $R>\delta$, we set $\eta_R(x)\coloneqq\eta(x/R)$ for $x\in\R^N$.

Since $u\eta_R\to u$ in $L^q(\R^N)$ as $R\to\infty$, it remains to prove that
$$
\lim_{R\to\infty}[u(1-\eta_R)]_{\Wspdelta}=0.
$$
We have 
\begin{align*}
[u(1-\eta_R)]_{\Wspdelta}^p&=\int_{\R^N}{\int_{B_\delta}{\dfrac{|u(x)(1-\eta_R(x))-u(x+h)(1-\eta_R (x+h))|^p}{|h|^{N+sp}}\,\mathrm{d}h}\,\mathrm{d}x} \\
&\le 2^{p-1}(I+II),
\end{align*}
with
$$
I\coloneqq\int_{\R^N}\int_{B_\delta}{\dfrac{|u(x)-u(x+h)|^p|1-\eta_R (x+h)|^p}{|h|^{N+sp}}\,\mathrm{d}h}\,\mathrm{d}x,
$$
which tends to $0$ as $R\to\infty$ by dominated convergence, and
$$
II\coloneqq\int_{B_{2R+\delta}\setminus B_{R-\delta}}|u(x)|^p\int_{B_\delta}{\dfrac{|\eta_R(x)-\eta_R (x+h)|^p}{|h|^{N+sp}}\,\mathrm{d}h}\,\mathrm{d}x.
$$
To estimate $II$, we distinguish two cases.
\begin{enumerate}
\item \textbf{Case $p\ge Nq/(N+q)$}. Hölder’s inequality with exponents $q/p$ and $q/(q-p)$, followed by Minkowski’s integral inequality, gives
\begin{align*}
II&\le \left(\int_{\R^N\setminus B_{R-\delta}}{|u(x)|^q\,\mathrm{d}x}\right)^{p/q}\left(\int_{B_{3R}}{\left|\int_{B_\delta}{\dfrac{|\eta_R(x)-\eta_R (x+h)|^p}{|h|^{N+sp}}\,\mathrm{d}h}\right|^{q/(q-p)}\,\mathrm{d}x}\right)^{(q-p)/q} \\
&\le \left(\int_{\R^N\setminus B_{R-\delta}}{|u(x)|^q\,\mathrm{d}x}\right)^{p/q}\left(\int_{B_\delta}{\dfrac{1}{|h|^{N+sp}}\left|\int_{B_{3R}}{|\eta_R(x)-\eta_R (x+h)|^{qp/(q-p)}\,\mathrm{d}x}\right|^{(q-p)/q}\,\mathrm{d}h}\right) \\
&\le C_{N,p,q}R^{(Nq-Np-qp)/q}\left(\int_{\R^N\setminus B_{R-\delta}}{|u(x)|^q\,\mathrm{d}x}\right)^{p/q}\int_{B_\delta}{\dfrac{1}{|h|^{N+sp-p}}\,\mathrm{d}h} \\
&\le C_{N,p,q,s,\delta}R^{(Nq-Np-qp)/q}\left(\int_{\R^N\setminus B_{R-\delta}}{|u(x)|^q\,\mathrm{d}x}\right)^{p/q}.
\end{align*}
Since $Nq-Np-qp\le 0$ and the $L^q$ tail tends to zero, we obtain $II\to 0$ as $R\to\infty$.
\item \textbf{Case $1\le p<Nq/(N+q)$}. This case can occur only if $N\ge 2$ and $p<N$, and the condition $p<Nq/(N+q)$ is then equivalent to $q>p^*$. Hence Theorem~\ref{thm:q>p^*} gives $u\in L^{p^*}(\R^N)$. Applying Hölder's inequality with exponents $p^*/p$ and $N/p$, followed by Minkowski's integral inequality, we obtain
\begin{align*}
II&\le \left(\int_{\R^N\setminus B_{R-\delta}}{|u(x)|^{p^*}\,\mathrm{d}x}\right)^{p/p^*}\left(\int_{B_{3R}}{\left|\int_{B_\delta}{\dfrac{|\eta_R(x)-\eta_R (x+h)|^p}{|h|^{N+sp}}\,\mathrm{d}h}\right|^{N/p}\,\mathrm{d}x}\right)^{p/N} \\
&\le  \left(\int_{\R^N\setminus B_{R-\delta}}{|u(x)|^{p^*}\,\mathrm{d}x}\right)^{p/p^*}\left(\int_{B_\delta}{\dfrac{1}{|h|^{N+sp}}\left|\int_{B_{3R}}{|\eta_R(x)-\eta_R (x+h)|^N\,\mathrm{d}x}\right|^{p/N}\,\mathrm{d}h}\right) \\
&\le C_{N,p} \left(\int_{\R^N\setminus B_{R-\delta}}{|u(x)|^{p^*}\,\mathrm{d}x}\right)^{p/p^*}\int_{B_\delta}{\dfrac{1}{|h|^{N+sp-p}}\,\mathrm{d}h} \\
&\le C_{N,p,s,\delta} \left(\int_{\R^N\setminus B_{R-\delta}}{|u(x)|^{p^*}\,\mathrm{d}x}\right)^{p/p^*}.
\end{align*}
Thus $II\to0$ as $R\to\infty$.
\end{enumerate}
This proves the density result.
\end{proof}

\subsection{Equivalence of weak formulations of the peridynamic wave equation}

The density of smooth, compactly supported functions in $\Wspqdelta$ can be used to prove that the weak formulation of~\eqref{eq:peridynamic} given in~\cite[Definition~2.3]{CocDipMadVal} is equivalent to the one given in~\cite[Definition~4.3]{EmmPuh}, once the latter is adapted to the space $W^{s,p,2}_\delta(\R^N;\R^N)$. We point out that the existence of weak solutions is proved in~\cite{CocDipMadVal} only for $p\ge 2$, whereas the equivalence we establish below holds for any fixed $p>1$.

We fix $1<p<\infty$ and consider the function space
$$
\mathcal{X}\coloneqq\left\{u\colon\R^N\times[0,\infty)\to\R^N \,:\,u\in L^\infty_{\mathrm{loc}}([0,\infty);W^{s,p,2}_\delta(\R^N;\R^N)),\,\partial_t u\in L^\infty_{\mathrm{loc}}([0,\infty);L^2(\R^N;\R^N))\right\}.
$$
For the initial data in~\eqref{eq:peridynamic}, we assume that $u^0\in\WspduedeltaN$ and $v^0\in L^2(\R^N;\R^N)$.

We recall the peridynamic operator $\mathcal{L}_\delta^{s,p}$, which, for a function $u\colon\R^N\to\R^N$, is formally defined by
$$
\mathcal{L}^{s,p}_\delta u(x)\coloneqq 2\operatorname{PV}\int_{B_\delta(x)} \frac{|u(x)-u(y)|^{p-2}(u(x)-u(y))}{|x-y|^{N+sp}} \, \mathrm{d}y.
$$
More precisely, we define
$$
\mathcal{L}_\delta^{s,p}\colon\WspduedeltaN\to(\WspduedeltaN)^*
$$
by setting, for all $u,v\in\WspduedeltaN$,
\begin{equation}\label{eq:duality}
\langle\mathcal{L}^{s,p}_\delta u,v\rangle
\coloneqq \int_{\R^N}\int_{B_\delta(x)} \frac{|u(x)-u(y)|^{p-2}(u(x)-u(y))\cdot(v(x)-v(y))}{|x-y|^{N+sp}}\, \mathrm{d}y\,\mathrm{d}x,
\end{equation}
where $\langle\,\cdot\,,\,\cdot\,\rangle$ denotes the duality pairing between $(\WspduedeltaN)^*$ and $\WspduedeltaN$. The integral in~\eqref{eq:duality} is well defined. In fact, the proof of~\cite[Lemma~2.2]{CocDipMadVal} gives, for all $u,v\in \WspduedeltaN$,
\begin{equation}\label{cdmv2.2}
|\langle\mathcal{L}^{s,p}_\delta u,v\rangle|
\le [u]_{W^{s,p}_\delta(\R^N;\R^N)}^{p-1}[v]_{W^{s,p}_\delta(\R^N;\R^N)}.
\end{equation}
We recall the two definitions in the order given above.

\begin{definition}\label{CDMVweaksol}
Let $1<p<\infty$. A function $u\in\mathcal{X}$ is called a weak solution of~\eqref{eq:peridynamic} if, for every $\varphi\in C_c^\infty(\R^{N+1};\R^N)$, we have
\begin{equation}\label{CDMV}
\begin{aligned}
&\int_0^\infty\int_{\R^N}u(x,t)\cdot\partial_{tt}\varphi(x,t)\,\mathrm{d}x\,\mathrm{d}t+\int_0^\infty\langle\mathcal{L}^{s,p}_\delta u(\,\cdot\,,t),\varphi(\cdot,t)\rangle\,\mathrm{d}t \\
&\quad-\int_{\R^N}v^0(x)\cdot\varphi(x,0)\,\mathrm{d}x +\int_{\R^N}u^0(x)\cdot\partial_t\varphi(x,0)\,\mathrm{d}x=0.
\end{aligned}
\end{equation}
\end{definition}

\begin{lemma}\label{lem:weak-rep}
Let $1<p<\infty$ and $u\in\mathcal{X}$. Assume that, for every $\phi\in C_c^\infty((0,\infty))$ and every $w\in\WspduedeltaN$, we have
\begin{equation}\label{EP}
-\int_0^\infty \phi'(t)\int_{\R^N}\partial_t u(x,t)\cdot w(x)\,\mathrm{d}x\,\mathrm{d}t+\int_0^\infty \phi(t)\langle\mathcal{L}^{s,p}_\delta u(\cdot,t),w\rangle\,\mathrm{d}t=0.
\end{equation}
Then $u$ and $\partial_t u$ admit unique weakly continuous representatives,
still denoted by $u$ and $\partial_t u$, such that
$$
u\in C_w^0([0,\infty);W^{s,p,2}_\delta(\R^N;\R^N)),\qquad
\partial_t u\in C_w^0([0,\infty);L^2(\R^N;\R^N)).
$$
\end{lemma}

\begin{proof}
Fix $T>0$. Since $u\in W^{1,\infty}((0,T);L^2(\R^N;\R^N))$, it admits
a representative in $C^0([0,T];L^2(\R^N;\R^N))$. Moreover,
$u\in L^\infty((0,T);W^{s,p,2}_\delta(\R^N;\R^N))$. Hence,
by~\cite[Chapter~XVIII, Lemma~6]{Dautray_Lions},
$$
u\in C_w^0([0,T];W^{s,p,2}_\delta(\R^N;\R^N)).
$$

We define $g\colon(0,T)\to(\WspduedeltaN)^*$ by setting, for a.e.\
$t\in(0,T)$ and every $w\in\WspduedeltaN$,
$$
\langle g(t),w\rangle\coloneqq -\langle\mathcal{L}^{s,p}_\delta u(\cdot,t),w\rangle.
$$
By~\eqref{cdmv2.2}, we have
$$
\|g(t)\|_{(W^{s,p,2}_\delta(\R^N;\R^N))^*}
\le [u(\cdot,t)]_{W^{s,p}_\delta(\R^N;\R^N)}^{p-1}\quad\text{for a.e.\ }t\in (0,T).
$$
For all $w\in W^{s,p,2}_\delta(\R^N;\R^N)$, the map $t\mapsto\langle g(t),w\rangle$ is measurable by~\eqref{eq:duality}. Since $W^{s,p,2}_\delta(\R^N;\R^N)$ is separable and reflexive,
$g$ is strongly measurable. Therefore
$$
g\in L^\infty((0,T);(W^{s,p,2}_\delta(\R^N;\R^N))^*).
$$
By~\eqref{EP}, for all $\phi\in C_c^\infty((0,T))$ and
$w\in W^{s,p,2}_\delta(\R^N;\R^N)$, we have
$$
-\int_0^T\phi'(t)\int_{\R^N}\partial_t u(x,t)\cdot w(x)\,\mathrm{d}x\,\mathrm{d}t=\int_0^T\phi(t)\langle g(t),w\rangle\,\mathrm{d}t.
$$
Thus $\partial_{tt}u=g$ in the sense of distributions on $(0,T)$. Since $\partial_t u\in L^\infty((0,T);L^2(\R^N;\R^N))$, we obtain
$$
\partial_t u\in W^{1,\infty}((0,T);(W^{s,p,2}_\delta(\R^N;\R^N))^*).
$$
Hence $\partial_t u$ admits a representative in
$C^0([0,T];(W^{s,p,2}_\delta(\R^N;\R^N))^*)$. Applying~\cite[Chapter~XVIII, Lemma~6]{Dautray_Lions} once more, we conclude that
$$
\partial_t u\in C_w^0([0,T];L^2(\R^N;\R^N)).
$$
The conclusion follows since $T>0$ is arbitrary and weakly continuous
representatives are unique.
\end{proof}

\begin{definition}\label{EPweaksol}
Let $1<p<\infty$. A function $u\in\mathcal{X}$ is called a weak solution
of~\eqref{eq:peridynamic} if it satisfies~\eqref{EP} and the weakly
continuous representatives of $u$ and $\partial_t u$ satisfy
$$
u(\cdot,0)=u^0\quad\text{a.e.\ in }\R^N,\qquad \partial_t u(\cdot,0)=v^0
\quad\text{a.e.\ in }\R^N.
$$
\end{definition}

We can now prove the desired equivalence result.

\begin{proposition}\label{prop:sol-equiv}
Let $1<p<\infty$. A function $u\colon\R^N\times [0,\infty)\rightarrow \R^N$ is a weak solution in the sense of Definition~\ref{CDMVweaksol} if and only if it is a weak solution in the sense of Definition~\ref{EPweaksol}.
\end{proposition}

\begin{proof}
We first assume that $u$ is a weak solution in the sense of Definition~\ref{CDMVweaksol}. Let $\phi\in C_c^\infty ((0,\infty))$ and $w\in C_c^\infty (\R^N ;\R^N )$. Then, choosing $\varphi(x,t)=\phi (t)w(x)$ in~\eqref{CDMV}, we get
$$
\int_0^\infty\phi'' (t)\int_{\R^N}u(x,t)\cdot w(x)\,\mathrm{d}x\,\mathrm{d}t+\int_0^\infty\phi(t)\langle\mathcal{L}^{s,p}_\delta u(\,\cdot\,,t),w\rangle\,\mathrm{d}t=0.
$$
Since $u\in W^{1,\infty}_{\mathrm{loc}}((0,\infty);L^2(\R^N;\R^N))$, we can integrate the first term by parts in $t$ to obtain
\begin{equation}\label{EP2}
-\int_0^\infty\phi'(t)\int_{\R^N}\partial_t u(x,t)\cdot w(x)
\,\mathrm{d}x\,\mathrm{d}t +\int_0^\infty \phi(t)\langle\mathcal{L}^{s,p}_\delta u(\,\cdot\,,t),w\rangle \,\mathrm{d}t=0.
\end{equation}

Now let $w\in\WspduedeltaN$. By Theorem~\ref{thm:density}, applied componentwise, there exists a sequence $(w_n)_n\subset C_c^\infty(\R^N;\R^N)$ such that
$$
\|w_n-w\|_{L^2(\R^N;\R^N)}\to 0,\qquad [w_n-w]_{W^{s,p}_\delta(\R^N;\R^N)}\to 0,
$$
which implies that, as $n\rightarrow\infty$,
$$
\int_{\R^N}{\partial_t u(x,t)\cdot w_n(x)\,\mathrm{d}x}\to \int_{\R^N}\partial_t u(x,t)\cdot w(x)\,\mathrm{d}x\quad\text{for a.e.\ $t\in (0,\infty)$},
$$
and, using also~\eqref{cdmv2.2}, 
$$
\langle \mathcal{L}_\delta^{s,p}u(\,\cdot\,,t),w_n\rangle\to \langle \mathcal{L}_\delta^{s,p}u(\,\cdot\,,t),w\rangle\quad\text{for a.e.\ $t\in (0,\infty)$}.
$$
Hence, by the dominated convergence theorem,~\eqref{EP2} holds for every $w\in W^{s,p,2}_\delta(\R^N;\R^N)$, which proves~\eqref{EP}.

It remains to verify that the weakly continuous representatives of $u$
and $\partial_t u$ given by Lemma~\ref{lem:weak-rep} satisfy the initial conditions. Let $\phi\in C_c^\infty (\R)$ and $w\in C_c^\infty(\R^N;\R^N)$. We define $\varphi=\phi w$ and use integration by parts twice, which is possible by the weak continuity of $u$ and $\partial_t u$ and the fact that, as a consequence of~\eqref{EP}, $\partial_t u\in W^{1,\infty}_{\mathrm{loc}}([0,\infty);(W^{s,p,2}_\delta (\R^N ;\R^N ))^*)$. It follows that
\begin{align*}
&\int_0^\infty \phi(t)\langle \partial_{tt}u(t)+\mathcal{L}_\delta^{s,p}u(\,\cdot\,,t),w\rangle\,\mathrm{d}t \\
&\quad+\int_{\R^N}{\phi (0)(\partial_t u(x,0)-v^0(x))\cdot w(x)\,\mathrm{d}x}-\int_{\R^N}{\phi '(0)(u(x,0)-u^0(x))\cdot w(x)\,\mathrm{d}x}=0.
\end{align*}
Choose $T>0$ such that $\operatorname{supp}\phi\subset(-T,T)$. Approximating $\phi|_{(0,T)}$ in $L^1(0,T)$ by functions in $C_c^\infty((0,T))$ and applying the previous step, we obtain
$$
\int_0^\infty \phi(t)\langle \partial_{tt}u(t)+\mathcal{L}_\delta^{s,p}u(\,\cdot\,,t),w\rangle\,\mathrm{d}t=0.
$$
As a consequence, we derive
$$
\int_{\R^N}{\phi (0)(\partial_t u(x,0)-v^0(x))\cdot w(x)\,\mathrm{d}x}-\int_{\R^N}{\phi '(0)(u(x,0)-u^0(x))\cdot w(x)\,\mathrm{d}x}=0.
$$
Choosing $\phi$ first such that $\phi(0)=1$ and $\phi'(0)=0$, and then such that $\phi(0)=0$ and $\phi'(0)=1$, we recover both initial conditions by virtue of the arbitrariness of $w$ and the fundamental lemma of the calculus of variations.

We now prove the converse implication. Let $u$ be a weak solution in the sense of Definition~\ref{EPweaksol}. It is well known (see, for instance,~\cite[Theorem~39.2]{Treves}) that the space of finite linear combinations of products of functions in
$C_c^\infty(\R)$ and $C_c^\infty(\R^N;\R^N)$ is dense in $C_c^\infty(\R^{N+1};\R^N)$. Combining this density result with the initial conditions and the aforementioned regularity properties of $u$, which justify integration by parts, we readily deduce that~\eqref{EP} implies~\eqref{CDMV}.
\end{proof}

\begin{remark}
In~\cite{CocDipMadVal}, the authors consider more general
peridynamic operators $K_\delta^{s,p}$ of the form
$$
K_\delta^{s,p}u(x)
=\int_{B_\delta(x)}f(z-x,u(z)-u(x))\,\mathrm{d}z,
$$
where, under the assumption of hyperelasticity, the integrand
$f$ admits the representation
$$
f=\nabla_u\phi, \qquad
\phi(y,u)=C\frac{|u|^p}{|y|^{N+sp}}+\psi(y,u),
$$
with $C>0$, $0<s<1$, $1<p<\infty$, and $\psi$ satisfying the assumptions
in~\cite{CocDipMadVal}. By the same argument, the conclusion of Proposition~\ref{prop:sol-equiv} also holds for this more general class of peridynamic operators.
\end{remark}

\section{Faber--Krahn inequality for variational eigenvalues}\label{sec:faber-krahn}

Finally, we discuss how some of our results can be applied to variational eigenvalue problems. 
%Our objective is to prove that the infimum above is attained at a first eigenfunction of a ball $B_R$, and that the minimum eigenvalue enjoys two-sided estimates which depend on the ratio $\frac{\delta}{R}$.
Let $1\le p<\infty$ and $1\le q<\infty$. For a nonempty bounded
open set $\Omega\subset\R^N$, we define
$$
W_{\delta,0}^{s,p,q}(\Omega)\coloneqq\left\{u\in W_\delta^{s,p,q}(\mathbb R^N):u=0 \text{ a.e.\ in }\mathbb R^N\setminus\Omega\right\}.
$$
We then set
\begin{equation}\label{eq:eigenvalues}
\lambda_\delta^{s,p,q}(\Omega)
\coloneqq
\inf_{u\in W_{\delta,0}^{s,p,q}(\Omega)\setminus\{0\}}
\frac{[u]_{W^{s,p}_\delta(\R^N)}^p}
{\|u\|_{L^q(\Omega)}^p}.
\end{equation}

\begin{remark}
For $1\le p<N/s$ and $1\le q\le p_s^*$, Lemmas~\ref{lem:local-lp} and~\ref{WspdeltainWsp}, together with the fractional Sobolev inequality, yield
$$
W_{\delta,0}^{s,p,q}(\Omega)=W^{s,p}_0(\Omega)\coloneqq\left\{u\in W^{s,p}(\mathbb R^N):u=0 \text{ a.e.\ in }\mathbb R^N\setminus\Omega\right\}.
$$
Hence, one can equivalently write
$$
\lambda_\delta^{s,p,q}(\Omega)= \inf_{u\in W^{s,p}_0(\Omega)\setminus\{0\}} \frac{[u]^p_{W^{s,p}_\delta(\R^N)}}{\left\|u\right\|^p_{L^q(\Omega)}}.
$$
\end{remark}

\begin{theorem}
Let $1\le p<\infty$ and $1\le q<\infty$. Let $B_R$ be the ball centered at the origin such that $|B_R|=|\Omega|$. Then
$$
\lambda_\delta^{s,p,q}(\Omega)
\ge
\lambda_\delta^{s,p,q}(B_R).
$$
\end{theorem}

\begin{proof}
For any admissible $u$, let $u^*$ denote the Schwarz rearrangement of $|u|$. Since $u$ vanishes almost everywhere outside $\Omega$, its rearrangement $u^*$ vanishes almost everywhere outside $B_R$. Moreover, by equimeasurability and the finite-horizon P\'olya--Szeg\H{o} inequality obtained in Lemma~\ref{lem:psprinciplefinitehorizon}, we have
$$
\|u^*\|_{L^q(B_R)}=\|u\|_{L^q(\Omega)}, 
\qquad 
[u^*]^p_{W^{s,p}_\delta(\R^N)}\le[u]^p_{W^{s,p}_\delta(\R^N)}.
$$
Thus
$$
\lambda_\delta^{s,p,q}(B_R)
\le
\frac{\left[ u^* \right]^p_{W^{s,p}_\delta(\R^N)}}{\|u^*\|_{L^q(B_R)}^p}
\le
\frac{[u]^p_{W^{s,p}_\delta(\R^N)}}{\|u\|_{L^q(\Omega)}^p}.
$$
Taking the infimum over all nonzero admissible functions $u$ proves the assertion.
\end{proof}

The following lemma improves estimate~\eqref{Sobolevpsstar} for functions that vanish a.e.\ outside $\Omega$. It also entails a strictly positive lower bound for the eigenvalues in terms of the measure of $\Omega$.

\begin{lemma}\label{lem:fk-support}
Let $N\ge 2$, $1\le p<N$, and $1\le q\le p_s^*$. Then there exists a constant $C=C_{N,s,p,q}>0$ such that
$$
\|u\|_{L^q(\Omega)}
\le C\left(
\delta^{s-1}|\Omega|^{1/q-1/p^*}
+|\Omega|^{1/q-1/p_s^*}
\right)[u]_{W^{s,p}_\delta(\R^N)}\quad\text{for every }u\in W^{s,p}_0(\Omega).
$$
In particular,
\begin{equation}\label{eq:fk-lower-bound}
\lambda_\delta^{s,p,q}(\Omega)\ge\frac{1}{C^p\left(\delta^{s-1}|\Omega|^{1/q-1/p^*}+|\Omega|^{1/q-1/p_s^*}\right)^p}>0.
\end{equation}
\end{lemma}

\begin{proof}
In what follows, $C$ denotes a constant depending only on $N,s,p,q$. 

Let $\rho\in C_c^\infty(B_1)$ be a nonnegative function satisfying $\int_{\mathbb R^N}\rho(x)\,\mathrm{d}x=1$. Set
$$
\rho_\delta(x)\coloneqq\delta^{-N}\rho(x/\delta),
\qquad
v\coloneqq\rho_\delta*u,
\qquad
w\coloneqq u-v.
$$
Jensen's inequality gives
$$
\|w\|_{L^p(\mathbb R^N)}^p \le\int_{B_\delta}\rho_\delta(h)\|u-u(\,\cdot\,-h)\|_{L^p(\mathbb R^N)}^p\,\mathrm{d}h\le C\delta^{sp}[u]^p_{W^{s,p}_\delta(\R^N)}.
$$
Moreover, using that $\int_{\mathbb R^N}\nabla\rho_\delta(x)\,\mathrm{d}x=0$, we obtain
$$
\nabla v(x)
=
\int_{B_\delta}
\nabla\rho_\delta(h)\left(u(x-h)-u(x)\right)\,\mathrm{d}h.
$$
Consequently, by the triangle inequality and
Hölder's inequality,
$$
\|\nabla v\|_{L^p(\mathbb R^N)}
\le
C\delta^{s-1}[u]_{W^{s,p}_\delta(\R^N)}.
$$
By the definition of $w$, we have $[w]_{W_\delta^{s,p}(\mathbb R^N)} \le 2[u]_{W^{s,p}_\delta(\R^N)}$, so Lemma~\ref{WspdeltainWsp} gives
$$
[w]_{W^{s,p}(\mathbb R^N)}
\le
C\left(
[w]_{W_\delta^{s,p}(\mathbb R^N)}
+\delta^{-s}\|w\|_{L^p(\mathbb R^N)}
\right) 
\le C[u]_{W^{s,p}_\delta(\R^N)}.
$$
Applying the classical Sobolev inequality to $v$ and the
fractional Sobolev inequality to $w$, we conclude that
$$
\|v\|_{L^{p^*}(\mathbb R^N)}
\le
C\delta^{s-1}[u]_{W^{s,p}_\delta(\R^N)},
\qquad
\|w\|_{L^{p_s^*}(\mathbb R^N)}
\le
C[u]_{W^{s,p}_\delta(\R^N)}.
$$
Finally, Hölder's inequality gives, for $1\le q\le p_s^*$,
\begin{align*}
\|u\|_{L^q(\Omega)}
&\le
\|v\|_{L^q(\Omega)}+\|w\|_{L^q(\Omega)}\\
&\le
|\Omega|^{1/q-1/p^*}\|v\|_{L^{p^*}(\mathbb R^N)}
+
|\Omega|^{1/q-1/p_s^*}\|w\|_{L^{p_s^*}(\mathbb R^N)}\\
&\le
C\left(
\delta^{s-1}|\Omega|^{1/q-1/p^*}
+
|\Omega|^{1/q-1/p_s^*}
\right)[u]_{W^{s,p}_\delta(\R^N)}.
\end{align*}
Taking the infimum in~\eqref{eq:eigenvalues} yields~\eqref{eq:fk-lower-bound}.
\end{proof}

The next proposition shows that, in the subcritical range $1\le q<p_s^*$,
the infimum in~\eqref{eq:eigenvalues} is attained.

\begin{proposition}
Let $N\ge 2$, $1\le p<N$, and $1\le q<p_s^*$. Then the infimum defining
$\lambda_\delta^{s,p,q}(\Omega)$ is attained by a nonnegative
function $u$ satisfying
$$
\|u\|_{L^q(\Omega)}=1.
$$
For $\Omega=B_R$, a minimizer can be chosen radially nonincreasing.
\end{proposition}

\begin{proof}
Suppose that $q<p_s^*$, and let $(u_n)_n$ be a minimizing sequence with $\|u_n\|_{L^q(\Omega)}=1$ for every $n\in\mathbb{N}$. Replacing $u_n$ by $|u_n|$, we may and do assume $u_n\ge0$. By Lemma~\ref{lem:fk-support} with $q=p$, the sequence $(u_n)_n$ is bounded in $L^p(\R^N)$. Furthermore, by Lemma~\ref{WspdeltainWsp},
$$
[u_n]_{W^{s,p}(\mathbb R^N)} \le C\left( \left[ u_n \right]_{W^{s,p}_\delta(\R^N)} +\delta^{-s}\|u_n\|_{L^p(\mathbb R^N)} \right),
$$
for some constant $C=C_{N,s,p}>0$. Hence $(u_n)_n$ is bounded in $W^{s,p}(\mathbb R^N)$. By the Rellich--Kondrachov theorem, after passing to a subsequence, we obtain
$$
u_n\to u
\quad\text{strongly in }L^q(\Omega)\text{ and a.e.\ in }\mathbb R^N\text{ as $n\to\infty$}.
$$
By Fatou's lemma, we have that $u\in W_{\delta,0}^{s,p,q}(\Omega)$ and
$$
[u]_{W^{s,p}_\delta(\R^N)}
\le
\liminf_{n\to\infty}\left[ u_n \right]_{W^{s,p}_\delta(\R^N)}.
$$
Since $\|u\|_{L^q(\Omega)}=1$, the function $u$ is a minimizer.
Finally, on the ball, the P\'olya--Szeg\H{o} inequality~\eqref{eq:sdrpdelta} gives a nonnegative, radially nonincreasing minimizer.
\end{proof}

\begin{remark}
Uniqueness of minimizers for~\eqref{eq:eigenvalues} does not follow from~\cite[Lemma~A.2]{FraSei}, since the equality characterization requires a strictly decreasing kernel, whereas $K_{t,\delta}(z)\coloneqq e^{-t|z|^2}\chi_{B_\delta}(z)$ vanishes for $|z|\ge\delta$.
\end{remark}

The Euler--Lagrange equation for the Rayleigh quotient
in~\eqref{eq:eigenvalues} can be derived in a standard way.

\begin{proposition}
Let $N\ge 2$, $1<p<N$, and $1<q<p_s^*$. Let $u\ge 0$ be a minimizer normalized by $\|u\|_{L^q(\Omega)}=1$, and write $\lambda\coloneqq\lambda_\delta^{s,p,q}(\Omega)$. Then $u$ is a weak solution to
$$
\begin{cases}
\mathcal{L}_\delta^{s,p}u=\lambda u^{q-1},
&\text{in }\Omega,\\
u=0,
&\text{in }\mathbb R^N\setminus\Omega,
\end{cases}
$$
namely, for every $\varphi\in W_{\delta,0}^{s,p,q}(\Omega)$, we have
$$
\int_{\mathbb R^N}\int_{B_\delta(x)}
\frac{
|u(x)-u(y)|^{p-2}(u(x)-u(y))
(\varphi(x)-\varphi(y))
}{
|x-y|^{N+sp}
}\,\mathrm{d}y\,\mathrm{d}x
=
\lambda\int_\Omega u(x)^{q-1}\varphi(x)\,\mathrm{d}x.
$$
\end{proposition}

We finally derive two-sided estimates for $\lambda_\delta^{s,p,q}(B_R)$
that depend on the ratio $\delta/R$.

\begin{proposition}
Let $N\ge 2$, $1\le p<N$, and $1\le q\le p_s^*$. There exist
two constants $c=c_{N,s,p,q}>0$ and $C=C_{N,s,p,q}>0$ such that,
for every $R>0$,
$$
c\min\{\delta,R\}^{p(1-s)}R^{N-p-Np/q}\le \lambda_\delta^{s,p,q}(B_R)\le
C\min\{\delta,R\}^{p(1-s)}R^{N-p-Np/q}.
$$
In particular,
\begin{equation}\label{eq:regimes}
\lambda_\delta^{s,p,q}(B_R)
\asymp
\begin{cases}
R^{N-sp-Np/q}\asymp\lambda^{s,p,q}(B_R), & \text{if }R\le\delta,\\
\delta^{p(1-s)}R^{N-p-Np/q}\asymp\delta^{p(1-s)}\lambda^{1,p,q}(B_R), & \text{if }R\ge\delta,
\end{cases}
\end{equation}
where
$$
\lambda^{s,p,q}(B_R)
\coloneqq
\inf_{u\in W^{s,p}_0(B_R)\setminus\{0\}}
\frac{[u]^p_{W^{s,p}(\R^N)}}
{\left\|u\right\|^p_{L^q(B_R)}},\qquad\lambda^{1,p,q}(B_R)
\coloneqq
\inf_{u\in W^{1,p}_0(B_R)\setminus\{0\}}
\frac{\left\|\nabla u\right\|^p_{L^p(B_R)}}
{\left\|u\right\|^p_{L^q(B_R)}}.
$$
\end{proposition}

\begin{proof}
Taking $\Omega=B_R$ in~\eqref{eq:fk-lower-bound}, we obtain
$$
\lambda_\delta^{s,p,q}(B_R)\ge\frac{c}{\left(\delta^{s-1}R^{N/q-N/p+1}+R^{N/q-N/p+s}\right)^p},
$$
for some constant $c=c_{N,s,p,q}>0$. Using $(a+b)^{-p}\ge 2^{-p}\min\{a^{-p},b^{-p}\}$, this gives the claimed lower bound.

For the upper bound, fix a nonzero function $\varphi\in C_c^\infty(B_1)$ and set
$$
u_R(x)\coloneqq\varphi(x/R),\quad x\in\R^N.
$$
Then
\begin{equation}\label{eq:dentest}
\|u_R\|_{L^q(B_R)}^p=R^{Np/q}\|\varphi\|_{L^q(B_1)}^p.
\end{equation}
We first observe that
\begin{equation}\label{eq:numtest1}
\left[ u_R \right]^p_{W^{s,p}_\delta(\R^N)}
\le
[u_R]_{W^{s,p}(\mathbb R^N)}^p
=
R^{N-sp}[\varphi]_{W^{s,p}(\mathbb R^N)}^p.
\end{equation}
Next, the estimate
$$
\|u(\,\cdot\,+h)-u\|_{L^p(\mathbb R^N)}
\le |h|\|\nabla u\|_{L^p(\mathbb R^N)}
$$
implies
\begin{equation}\label{eq:numtest2}
\left[ u_R \right]^p_{W^{s,p}_\delta(\R^N)}\le
\|\nabla u_R\|_{L^p(\mathbb R^N)}^p
\int_{B_\delta}|h|^{p-N-sp}\,\mathrm{d}h=
\frac{\omega_{N-1}}{p(1-s)}
\delta^{p(1-s)}R^{N-p}
\|\nabla\varphi\|_{L^p(B_1)}^p.
\end{equation}
Dividing~\eqref{eq:numtest1} and~\eqref{eq:numtest2} by~\eqref{eq:dentest} and taking the smaller of the two bounds gives the claimed upper bound. Finally, we notice that the ratio $\frac{\delta}{R}$ dictates the bounds as claimed in~\eqref{eq:regimes} since
$$
\frac{
\delta^{p(1-s)}R^{N-p-Np/q}
}{
R^{N-sp-Np/q}
}
=
\left(\frac{\delta}{R}\right)^{p(1-s)}.
$$
The comparisons with $\lambda^{s,p,q}(B_R)$ and $\lambda^{1,p,q}(B_R)$
follow by scaling from the unit ball.
\end{proof}

\begin{remark}
At the critical exponent $q=p_s^*$, the Faber--Krahn inequality and the two-sided estimates~\eqref{eq:regimes} still hold. The compactness argument used above does not establish attainment of the infimum in this case.

Moreover, let us show that, when $q>p_s^*$, the infimum is trivial. Indeed, choose $x_0\in\Omega$ and a nonzero function $\varphi\in C_c^\infty(B_1)$. For sufficiently small $\epsilon>0$, the function
$$
u_\epsilon(x)
=
\varphi\!\left(\frac{x-x_0}{\epsilon}\right)
$$
is supported in $\Omega$, and
$$
\frac{\left[ u_\epsilon \right]^p_{W^{s,p}_\delta(\R^N)}}
{\|u_\epsilon\|_{L^q(\Omega)}^p}
\le
C\epsilon^{N-sp-Np/q}\to 0\quad\text{as }\epsilon\to 0,
$$
where $C$ is independent of $\epsilon$. Therefore,
$$
\lambda_\delta^{s,p,q}(\Omega)=0\quad\text{for every }q>p_s^*.
$$
\end{remark}

\bigskip

\textsc{Acknowledgements:} The authors are grateful to Giuseppe Cosma Brusca for useful discussions and suggestions on the topic. 

The authors are members of GNAMPA - Istituto Nazionale di Alta Matematica (INdAM). M.C.~and A.C.~have been partially supported by the INdAM - GNAMPA 2026 project \enquote{Analisi variazionale per operatori locali e nonlocali possibilmente singolari o degeneri}. M.C.~acknowledges the support of the Italian \enquote{National Centre for HPC, Big Data and Quantum Computing} - Spoke 5 \enquote{Environment and Natural Disasters}. F.S.~has been partially supported by the INdAM - GNAMPA 2026 project \enquote{Sistemi multi-agente e replicatore: derivazione particellare e ottimizzazione}.

\medskip

\textsc{AI statement}: AI-assisted tools were used exclusively for language editing and improving the English of the manuscript. The authors take full responsibility for its content.

\medskip

\textsc{Data availability}: No data were generated or analyzed in this study.

\medskip

\textsc{Conflict of interest}: The authors have no conflict of interest to declare for this article.

\raggedbottom

\printbibliography

\end{document}